\documentclass[11pt]{amsart}
\usepackage{amsmath,amssymb,amsthm}
\usepackage[margin=1in]{geometry}
\usepackage[T1]{fontenc}
\usepackage{lmodern}
\usepackage[hidelinks]{hyperref}
\usepackage{orcidlink}

\newtheorem{theorem}{Theorem}[section]
\newtheorem{lemma}[theorem]{Lemma}
\newtheorem{proposition}[theorem]{Proposition}
\newtheorem{corollary}[theorem]{Corollary}
\theoremstyle{remark}
\newtheorem{remark}[theorem]{Remark}

\newcommand{\Wf}{\mathcal W}
\newcommand{\AT}{\mathcal A_T}
\newcommand{\BT}{\mathcal B_T}
\newcommand{\clow}{c_{p,q}}

\begin{document}

\title[Sharp constants for the Hardy inequality on trees]{Sharp two-sided constants for the weighted Hardy inequality on trees in the case $q<p$}

\author[Saikat Kanjilal]{Saikat Kanjilal\,\orcidlink{0000-0002-4359-8343}}
\address{Department of Mathematics, JIS University, Kolkata 700109, West Bengal, India}
\email{saikat.kanjilal.07@gmail.com}


\begin{abstract}
Let $T$ be a rooted tree with a countable vertex set, let $1<p<\infty$ and let $0<q<p$. We study the weighted Hardy operator on $T$ from $\ell^p(\rho)$ to $\ell^q(\mu)$. For $1<q<p$ Arcozzi (2005) characterized the trace (Carleson) measures $\mu$ for this operator by the condition $\mathcal W<\infty$, where $\mathcal W$ is a functional of the discrete Wolff potential of $\mu$. The constants in that characterization were not made explicit. We prove that the least constant $C_*$ satisfies $C_*\ge c_{p,q}\mathcal W$ for all $0<q<p$, with $c_{p,q}=q^{1/p}((p-q)/(p-1))^{1/p'}$. The lower factor $c_{p,q}$ is best possible. It is approached by finite chains with power-law weights. When $q\neq1$ and $0<\mathcal W<\infty$ the lower bound is strict. The factor is then never attained. The upper bound $C_*\le\mathcal W$ with the optimal factor $1$ follows from the Schur test for positive operators and H\"older's inequality. We include it for completeness. The factor $1$ is attained by point masses. Branching thus changes neither best constant. The same two-sided bounds hold on the half-line for general Borel measures (input measure finite on each $(0,x]$, $\sigma$-finite output measure). There the lower bound is strict when $q\neq1$ and $0<\mathcal W<\infty$. We also show that two functionals of Maz'ya--Rozin type (the second for $1<q<p$) do not control $C_*$ on trees.
\end{abstract}

\maketitle

\section{Introduction}

Let $1<p<\infty$ and $0<q<p$. The weighted Hardy inequality on the half-line in the case $q<p$ was characterized by Maz'ya and Rozin for $q\ge1$ \cite[Section 1.3.3 and Section 1.3.7, p.~63]{Ma11} and by Sinnamon \cite{Si91} and Sinnamon and Stepanov \cite{SS96} for $0<q<1$. Persson, Stepanov and Wall \cite{PSW07} gave scales of equivalent conditions for $0<q<p$ with $q\ne1$. Their Corollary 3, which is cited in Section~\ref{sec:cor}, is stated for $1<q<p$. In all these results the least constant is equivalent to the characterizing functional, with constants depending only on $p$ and $q$. Morneau-Gu\'erin \cite{MG26} gave exact discrete reductions of weighted Hardy inequalities for averages over nested sets, including the range $0<q<p$.

On trees the Hardy operator is a sum along geodesics. Arcozzi, Rochberg and Sawyer \cite[Theorem~3]{ARS02} characterized the discrete inequality for $1<p\le q<\infty$ and used it for Carleson measures of analytic Besov spaces. Evans, Harris and Pick \cite[Theorems 3.1 and 3.3]{EHP95} characterized boundedness on metric trees for all $p,q\in[1,\infty]$ with two-sided bounds. The two bounds differ by the factor $4$ for $p\le q$ and for $q<p$. For equal exponents this is recalled in \cite[Appendix A]{LO23}. For $q<p$ their functional is a supremum over decompositions of the tree and is not the Wolff functional $\Wf$ below. Vasil'eva \cite{Va15} obtained order estimates for summation operators on discrete trees, including the case $q\le p$, under additional conditions on the weights. Arcozzi, Chalmoukis, Levi and Mozolyako \cite{ACLM23} surveyed the case $p=q$ on discrete trees. Parfenov \cite{Pa24} gave new proofs of the Arcozzi--Rochberg--Sawyer criteria for $1<p\le q<\infty$. For $p=q$ one of them gives the optimal factor $p$ \cite[Theorem~5.1 and p.~60]{Pa24}. He set the case $1<q<p<\infty$ aside for a separate study \cite[p.~38]{Pa24}. L\'opez-Garc\'ia and Ojea \cite{LO23} proved a sufficient condition with an explicit constant for a discrete Hardy inequality on trees with equal exponents. They also recall from \cite{EHP95} that the chain condition is necessary but not sufficient on trees that are not chains. L\'opez-Garc\'ia and Rodriguez \cite{LR26} used a Hardy-type averaging operator on a spanning tree to prove a global Poincar\'e inequality on weighted graphs in the sense of John, with equal exponents. Cavina \cite{Ca26} found an explicit Bellman function and the sharp constant for the dual inequality on dyadic trees when $p=q$. For $q<p$ the discrete setting was fixed by Arcozzi \cite{Ar05}. We recall it now.

Let $T$ be a tree with a countable vertex set and a distinguished vertex $o$, the root. The tree need not be locally finite. For vertices $x,y$ we write $y\le x$ if $y$ lies on the geodesic $[o,x]$. Put $P(x)=[o,x]$ and $S(y)=\{x\in T: x\ge y\}$. For $y\ne o$ let $y^-$ be the parent of $y$. For $\varphi:T\to[0,\infty)$ let
\[
I\varphi(x)=\sum_{y\in P(x)}\varphi(y).
\]
Let $\rho:T\to(0,\infty)$ be a weight and let $\mu:T\to[0,\infty)$ be a nonzero function, which we identify with the measure $\mu(E)=\sum_{x\in E}\mu(x)$. Let $C_*\in[0,\infty]$ be the least constant in
\begin{equation}\label{eq:hardy}
\Big(\sum_{x\in T}\mu(x)\,I\varphi(x)^q\Big)^{1/q}\le C\Big(\sum_{x\in T}\varphi(x)^p\rho(x)\Big)^{1/p}\qquad(\varphi\ge0).
\end{equation}
Put $p'=p/(p-1)$, $\sigma=\rho^{1-p'}$, $1/r=1/q-1/p$ and $M(y)=\mu(S(y))$. The discrete Wolff potential of $\mu$ is
\begin{equation}\label{eq:wolff}
W(\mu)(x)=\sum_{y\in P(x)}\sigma(y)M(y)^{p'-1},
\end{equation}
and we set
\begin{equation}\label{eq:Wf}
\Wf=\Big(\sum_{x\in T}\mu(x)\,W(\mu)(x)^{r/p'}\Big)^{1/r}\in(0,\infty].
\end{equation}
Here and below $0\cdot\infty=0$ and $1/\infty=0$. Since $r/p'=q(p-1)/(p-q)$, Arcozzi's theorem \cite[Theorem 1.4]{Ar05} states that \eqref{eq:hardy} holds with a finite constant if and only if $\Wf<\infty$, provided $1<q<p$. His proof uses duality and a maximal function on the tree. It follows Cascante, Ortega and Verbitsky \cite{COV00}. In \cite{COV04} the same authors proved such characterizations for general dyadic kernels on $\mathbb R^n$ under a bounded oscillation condition. They treated $0<q<1$ in \cite{COV06} by a different method, which also covers $1\le q<p$. H\"anninen and Verbitsky \cite{HV20} characterized the two-weight inequality for positive dyadic operators in the range $0<q<1\le p$. For $0<q<1<p<\infty$ they also introduced a scale of discrete Wolff potential conditions depending on a parameter $\gamma$ \cite[Theorem 1.3]{HV20}. These conditions are necessary but not sufficient in general for $0<\gamma<q$ and sufficient but not necessary in general for $\gamma\ge1$. None of these works gives explicit values for the constants that compare the least constant with the characterizing functional.

One of the aims of this paper is to determine the best constants in the two-sided estimate between $C_*$ and $\Wf$. Let
\begin{equation}\label{eq:clow}
\clow=q^{1/p}\Big(\frac{p-q}{p-1}\Big)^{1/p'} .
\end{equation}
We have $\clow\le1$, with equality only for $q=1$, because $c_{p,1}=1$ and $\frac{d}{dq}\log\clow=(1-q)/(q(p-q))$.

\begin{theorem}\label{thm:main}
Let $T$, $\rho$ and $\mu$ be as above, let $1<p<\infty$ and $0<q<p$.
\begin{enumerate}
\item $C_*\le\Wf$. If $W(\mu)$ takes one finite value on $\{\mu>0\}$, then $C_*=\Wf$. This holds in particular when $\mu$ is a point mass.
\item $C_*\ge\clow\Wf$. If $q\ne1$ and $\Wf<\infty$, then $C_*>\clow\Wf$.
\item For every $\varepsilon>0$ there are a finite chain $T$, a weight $\rho$ and a function $\mu$ with $0<\Wf<\infty$ and $C_*<(\clow+\varepsilon)\Wf$.
\end{enumerate}
\end{theorem}

In particular, for every $0<q<p$, \eqref{eq:hardy} holds with a finite constant if and only if $\Wf<\infty$. Also $C_*=\Wf$ when $q=1$. This identity is \cite[Lemma~5.1]{Pa24}, where it is stated for finite measures on a tree with a boundary. Over all rooted trees, weights and functions $\mu$ with $\Wf<\infty$ the ratio $C_*/\Wf$ has supremum $1$ and infimum $\clow$. The supremum is attained on finite chains and the infimum is approached by finite chains (Corollary~\ref{cor:branching}).

Part (1) for $1\le q<p$ can also be obtained by running the proof of \cite[Theorem 2.7]{COV04} on a tree, where the discrete Wolff inequality used there becomes an identity. For all $0<q<p$ we follow the scheme of the sufficiency proof of \cite[Theorem 2.1]{COV06}. It consists of a $(p,p)$ inequality for the measure $\mu W(\mu)^{1-p}$ and H\"older's inequality. On a tree the $(p,p)$ inequality holds with the constant $1$.

\begin{lemma}\label{lem:A2}
For every $\mu$ and every $\varphi\ge0$,
\begin{equation}\label{eq:A2}
\sum_{x\in T}\mu(x)\,W(\mu)(x)^{1-p}\,I\varphi(x)^p\le\sum_{x\in T}\varphi(x)^p\rho(x),
\end{equation}
where terms with $\mu(x)=0$ or $W(\mu)(x)=\infty$ are zero. The constant $1$ is best possible.
\end{lemma}

Lemma~\ref{lem:A2} is the tree form of \cite[Lemma 2.3]{COV06}, whose constant depends on $p$ and on the oscillation constant. It is also a case of the Schur test for positive operators. If $\mu(T)=\infty$, then $W(\mu)\equiv\infty$ and \eqref{eq:A2} is trivial. Let $\mu(T)<\infty$. Let $Jg=I(g\sigma)$ act from $\ell^p(\sigma)$ to $\ell^p(\mu W(\mu)^{1-p})$ and take the test function $M^{p'-1}$ on $\{M>0\}$. Then $JM^{p'-1}=W(\mu)$. The formal adjoint of $J$ with respect to these two measures is the transposed kernel on nonnegative functions. It maps $W(\mu)^{p-1}$ to $M=(M^{p'-1})^{p-1}$, which makes the weight $v_g$ of \cite[(2.1)]{Si05} with $q=p$ equal to $1$. Theorem 2.1 of \cite{Si05} now gives \eqref{eq:A2}. The extremal part of that theorem gives the optimality of the constant $1$ whenever $0<\sum_x\mu(x)W(\mu)(x)<\infty$, for instance for a point mass. Sinnamon's weighted form of Schur's lemma \cite[Theorem 3.1]{Si02} gives the same best constant directly when $\sum_x\mu(x)W(\mu)(x)<\infty$. The same test function gives $\lambda=1$ in \cite[Theorem 3, (4-9)]{HS90}. Our proof is the pathwise form of this argument. It is a H\"older inequality with the weight $1/M$ followed by Fubini's theorem.

The factor $\clow$ is not new on the half-line. It is the factor $\lambda^\flat_{p,q}$ of \cite[Theorem 2.7(1)]{Ka26}, where it is a lower factor for $C_*$ relative to a functional $\mathcal A$ of Maz'ya--Rozin type. Corollary~\ref{cor:line} below contains that bound (see Section~\ref{sec:remarks}). On the half-line and for $0<q\le1$, the upper bound $C_*\le\Wf$ of Corollary~\ref{cor:line} and its H\"older argument appear as \cite[(5.5)]{Ka26} in the proof of \cite[Theorem 2.5(1)]{Ka26}. To our knowledge, the factor $\clow$ in Theorem~\ref{thm:main}(2), its strictness for $q\ne1$ and its optimality on finite chains are new on trees. The same holds for the strict lower bound on the half-line in Proposition~\ref{prop:linestrict}. Corollary~\ref{cor:branching} on branching is a direct consequence of Theorem~\ref{thm:main}. The upper factor $1$ for all $0<q<p$ and its optimality follow from the Schur test \cite{Si02,Si05,HS90} and H\"older's inequality (see the comment after Lemma~\ref{lem:A2}). We include them for completeness. For $0<q\le1$ the characterization of \eqref{eq:hardy} by $\Wf<\infty$ is not stated in \cite{Ar05}. For dyadic kernels on $\mathbb R^n$ this range is covered by \cite[Theorem~2.1]{COV06} under the oscillation condition. On trees the case $q=1$ is \cite[Lemma~5.1]{Pa24}. It also follows from the duality argument in the remark after \cite[Theorem~2.1]{COV06}, since on a tree the discrete Wolff inequality becomes an identity. The lower bound in Theorem~\ref{thm:main}(2) is proved with an explicit test function. Part (3) uses a finite chain obtained by discretizing the power-law half-line pair of \cite[Section 5.3]{Ka26}. For $1\le q<p$ that pair gives the optimality in \cite[Theorem 2.5(2)]{Ka26}. Away from the root its weights are constant multiples of powers of the ancestral mass $\sigma(P(x))$, which grows geometrically with the depth.

Section~\ref{sec:upper} proves part (1) and Lemma~\ref{lem:A2}. Section~\ref{sec:lower} proves part (2). Section~\ref{sec:sharp} proves part (3). Section~\ref{sec:cor} gives two corollaries, one on branching and one on the half-line with general measures. It also proves that the lower bound on the half-line is strict when $q\ne1$ and $0<\Wf<\infty$ (Proposition~\ref{prop:linestrict}). Section~\ref{sec:remarks} shows that two functionals of Maz'ya--Rozin type (the second for $1<q<p$) do not control $C_*$ on trees. For $0<q<1$ the second is not bounded by a multiple of $C_*$ (Remark~\ref{rem:Bsmall}). For $1\le q<p$ it is bounded by $C_*$ on every tree (Proposition~\ref{prop:BC}). That section also compares the results with \cite{Ve18} and \cite{Ka26}.\enlargethispage{\baselineskip}

\section{The upper bound}\label{sec:upper}

Throughout we write $\varphi=g\sigma$ with $g\ge0$. Since $\sigma^p\rho=\sigma$, the right side of \eqref{eq:hardy} becomes $C(\sum g^p\sigma)^{1/p}$. We write $H=I(g\sigma)$ and $F=W(\mu)$. With $a_y=\sigma(y)M(y)^{p'-1}$ we have $F(x)=\sum_{y\in P(x)}a_y$. We use the identity
\begin{equation}\label{eq:fubini}
\sum_{x\in T}\mu(x)\sum_{y\in P(x)}c(y)=\sum_{y\in T}c(y)M(y)\qquad(c:T\to[0,\infty]),
\end{equation}
which holds by Tonelli's theorem because $y\in P(x)$ if and only if $x\in S(y)$. If $\mu(x)>0$ and $y\in P(x)$, then $M(y)\ge\mu(x)>0$.

\begin{lemma}\label{lem:path}
Let $\mu(x)>0$ and $F(x)<\infty$. Put $\Gamma(x)=\sum_{y\in P(x)}g(y)^p\sigma(y)/M(y)$. Then
\begin{equation}\label{eq:path}
H(x)\le\Gamma(x)^{1/p}F(x)^{1/p'} .
\end{equation}
\end{lemma}

\begin{proof}
Write $g\sigma=(g\sigma^{1/p}M^{-1/p})(\sigma^{1/p'}M^{1/p})$ on $P(x)$. Since $p'/p=p'-1$, H\"older's inequality for the sum over $P(x)$ gives \eqref{eq:path}.
\end{proof}

\begin{remark}\label{rem:bellman}
Lemma~\ref{lem:path} has a supersolution form. The function $\mathfrak B(\Gamma,F)=\Gamma^{1/p}F^{1/p'}$ is concave and positively homogeneous of degree one on $[0,\infty)^2$. Such a function is superadditive. Passing from $y^-$ to $y$ increases $(\Gamma,F)$ by $(g(y)^p\sigma(y)/M(y),a_y)$. The value of $\mathfrak B$ at this increment is $g(y)\sigma(y)$. It follows that $\mathfrak B(\Gamma,F)-H$ is nonnegative and nondecreasing along each $P(x)$ on which $0<M<\infty$. Three quantities $(H,\Gamma,F)$ carry the argument. The Bellman function of \cite{Ca26} treats the case $p=q$ under a testing condition and uses four variables.
\end{remark}

\begin{proof}[Proof of Lemma~\ref{lem:A2}]
Let $\mu(x)>0$ and $F(x)<\infty$. By \eqref{eq:path}, $\mu(x)F(x)^{1-p}H(x)^p\le\mu(x)\Gamma(x)$. Summing over $x$ and applying \eqref{eq:fubini} with $c=g^p\sigma/M$ on $\{0<M<\infty\}$ and $c=0$ elsewhere gives
\[
\sum_x\mu(x)F(x)^{1-p}H(x)^p\le\sum_{0<M(y)<\infty}g(y)^p\sigma(y)\le\sum_yg(y)^p\sigma(y).
\]
Since $\varphi=g\sigma$ and $\sigma^p\rho=\sigma$, this is \eqref{eq:A2}. For sharpness let $\mu=m\delta_x$ with $m>0$ and $\Sigma=\sigma(P(x))$. Then $M=m$ on $P(x)$. Take $g=m^{p'-1}$ on $P(x)$ and $g=0$ elsewhere. Then $H(x)=F(x)=m^{p'-1}\Sigma$. Both sides of \eqref{eq:A2} equal $m^{p'}\Sigma$.
\end{proof}

\begin{proof}[Proof of Theorem~\ref{thm:main}(1)]
There is nothing to prove if $\Wf=\infty$. Let $\Wf<\infty$. Then $F(x)<\infty$ whenever $\mu(x)>0$. For such $x$ we write
\[
\mu(x)H(x)^q=\big(\mu(x)F(x)^{1-p}H(x)^p\big)^{q/p}\big(\mu(x)F(x)^{r/p'}\big)^{q/r},
\]
which holds because $q/p+q/r=1$ and $(1-p)q/p+q/p'=0$. H\"older's inequality with the exponents $p/q$ and $r/q$ and Lemma~\ref{lem:A2} give
\[
\sum_x\mu(x)H(x)^q\le\Big(\sum_yg(y)^p\sigma(y)\Big)^{q/p}\Wf^q .
\]
Hence $C_*\le\Wf$.

For the equality case let $F=w$ on $\{\mu>0\}$ with $w<\infty$. Then $0<w$. Since $o\in P(x)$ for every $x$, we have $\sigma(o)\mu(T)^{p'-1}\le w$. Hence $M(y)\le\mu(T)<\infty$ for all $y$. Take $g=M^{p'-1}$. Then $g\sigma=a$ and $H(x)=F(x)=w$ for $\mu(x)>0$. By \eqref{eq:fubini} with $c=a$,
\[
\sum_yg(y)^p\sigma(y)=\sum_ya_yM(y)=\sum_x\mu(x)F(x)=\mu(T)\,w .
\]
Since $\sum\mu H^q=\mu(T)w^q$, the quotient of the left side of \eqref{eq:hardy} by $(\sum g^p\sigma)^{1/p}$ is $\mu(T)^{1/q-1/p}w^{1-1/p}=\mu(T)^{1/r}w^{1/p'}$. This is $\Wf$, because $\Wf^r=\mu(T)w^{r/p'}$. So $C_*\ge\Wf$. A point mass $\mu=m\delta_x$ satisfies the assumption.
\end{proof}

\section{The lower bound}\label{sec:lower}

Put
\[
\beta=\frac{q-1}{p-q} .
\]
Then $\beta+1=(p-1)/(p-q)$ and $\beta p+1=q(\beta+1)=r/p'$. The condition $\beta>-1/p$ is equivalent to $q(p-1)>0$, which holds. So $\beta>-1/p>-1$ for every $0<q<p$, which makes $t^\beta$ and $t^{\beta p}$ integrable near $0$. A direct computation gives
\begin{equation}\label{eq:cbeta}
\frac{(\beta p+1)^{1/p}}{\beta+1}=q^{1/p}\Big(\frac{p-1}{p-q}\Big)^{1/p-1}=\clow .
\end{equation}

\begin{proof}[Proof of Theorem~\ref{thm:main}(2)]
\emph{Step 1. Reduction to $\Wf<\infty$.} Enumerate the vertices as $v_1,v_2,\ldots$ and let $T_n=P(v_1)\cup\dots\cup P(v_n)$. Each $T_n$ is a finite set that contains the ancestors of its elements. Let $\mu_n=\mu\mathbf 1_{T_n}$. Let $M_n$ be the function $M$ of $\mu_n$ and let $\Wf(\mu_n)$ be the functional $\Wf$ of $\mu_n$. Then $M_n\uparrow M$ and $W(\mu_n)\uparrow W(\mu)$ pointwise. By monotone convergence $\Wf(\mu_n)\uparrow\Wf(\mu)$. Each $\Wf(\mu_n)$ is finite, since it is a finite sum and $M_n\le\mu(T_n)<\infty$. Since $\mu_n\le\mu$, the least constant for $\mu_n$ is at most $C_*$. For large $n$ we also have $\mu_n\ne0$. It is enough to prove $C_*\ge\clow\Wf$ when $0<\Wf<\infty$. In this case $M(y)<\infty$ and $F(y)<\infty$ for every $y$ with $M(y)>0$. Indeed, such a $y$ lies on $P(x)$ for some $x$ with $\mu(x)>0$. For this $x$ we have $a_y\le F(y)\le F(x)<\infty$.

\emph{Step 2. The test function.} For $y$ with $M(y)>0$ we have $a_y>0$. Put $F(y^-)=F(y)-a_y$. Then $F(o^-)=0$ and $F(y^-)=F$ at the parent of $y$ for $y\ne o$. Let
\[
\tau(y)=\frac1{a_y}\int_{F(y^-)}^{F(y)}t^\beta\,dt,\qquad g(y)=M(y)^{p'-1}\tau(y),
\]
and $g(y)=0$ when $M(y)=0$. The integral is finite because $\beta>-1$.

\emph{Step 3. The output.} We have $g(y)\sigma(y)=a_y\tau(y)=\int_{F(y^-)}^{F(y)}t^\beta\,dt$. Let $\mu(x)>0$. The intervals $[F(y^-),F(y)]$, $y\in P(x)$, tile $[0,F(x)]$. Summing over $P(x)$ gives
\begin{equation}\label{eq:output}
H(x)=\int_0^{F(x)}t^\beta\,dt=\frac{F(x)^{\beta+1}}{\beta+1}.
\end{equation}

\emph{Step 4. The input.} Since $(p'-1)p=p'$, we have $g^p\sigma=\sigma M^{p'}\tau^p=a_yM(y)\tau(y)^p$. Jensen's inequality for the convex function $u\mapsto u^p$ and the probability measure $dt/a_y$ on $[F(y^-),F(y)]$ gives
\begin{equation}\label{eq:jensen}
\tau(y)^p\le\frac1{a_y}\int_{F(y^-)}^{F(y)}t^{\beta p}\,dt .
\end{equation}
By \eqref{eq:fubini} and the tiling of Step 3,
\begin{equation}\label{eq:input}
\sum_yg(y)^p\sigma(y)\le\sum_yM(y)\int_{F(y^-)}^{F(y)}t^{\beta p}\,dt=\sum_x\mu(x)\frac{F(x)^{\beta p+1}}{\beta p+1}=\frac{\Wf^r}{\beta p+1}.
\end{equation}

\emph{Step 5. Conclusion.} By \eqref{eq:output} and $q(\beta+1)=r/p'$ we get $\sum_x\mu(x)H(x)^q=(\beta+1)^{-q}\Wf^r$. By \eqref{eq:input} the sum $\sum_yg(y)^p\sigma(y)$ is finite. It is positive because $H(x)>0$ when $\mu(x)>0$. Combining with \eqref{eq:input} and $r(1-q/p)=q$ gives
\[
C_*^q\ge\frac{\sum_x\mu(x)H(x)^q}{(\sum_yg(y)^p\sigma(y))^{q/p}}\ge\frac{(\beta p+1)^{q/p}}{(\beta+1)^q}\,\Wf^{r-rq/p}=\clow^q\,\Wf^q
\]
by \eqref{eq:cbeta}.

\emph{Step 6. Strictness.} Let $q\ne1$ and $0<\Wf<\infty$. Then $\beta\ne0$. So $t^\beta$ is not constant on any interval of positive length. Jensen's inequality \eqref{eq:jensen} is then strict for each $y$ with $M(y)>0$, since $u\mapsto u^p$ is strictly convex. Such vertices exist because $\mu\ne0$. Since all terms in \eqref{eq:input} are finite, the inequality in \eqref{eq:input} is strict. Step 5 then gives $C_*>\clow\Wf$.
\end{proof}

At $q=1$ we have $\beta=0$ and $g=M^{p'-1}$. Steps 3 and 4 are then identities, in accordance with Theorem~\ref{thm:main}(1).

\section{Sharpness of the lower factor on a chain}\label{sec:sharp}

In this section we prove Theorem~\ref{thm:main}(3). Here the letters $a$, $c$, $m$ and $\delta_m$ denote numbers. Put $\gamma=q/p'$, $a=1-q/p$ and $b=r/p'$. Then
\begin{equation}\label{eq:exps}
\gamma(p'-1)=\frac qp,\qquad ab=\gamma,\qquad (p'-1)b=\frac rp .
\end{equation}
Fix $h>0$ and an integer $N\ge1$. Let $s_k=e^{kh}$ for $0\le k\le N+1$ and $L=(N+1)h$. Let $T$ be the chain $v_0<v_1<\dots<v_N$ with root $v_0$. Define the weight through $\sigma$ by
\[
\sigma(v_0)=1,\qquad \sigma(v_k)=s_k-s_{k-1}\quad(1\le k\le N),
\]
and let $\mu(v_k)=s_k^{-\gamma}-s_{k+1}^{-\gamma}$. Then $\sigma(P(v_k))=s_k$. With $c=s_{N+1}^{-\gamma}$ we have $M(v_k)=s_k^{-\gamma}-c$. We write $M_k$, $\sigma_k$, $\mu_k$ and $F_k$ for the values at $v_k$. This chain discretizes the power-law half-line pair of \cite[Section 5.3]{Ka26}, without its atom at $s_{N+1}$. The vertex $v_k$ carries the mass of $\gamma x^{-\gamma-1}\,dx$ on $[s_k,s_{k+1})$ and the Lebesgue measure of $(s_{k-1},s_k]$, with $(0,1]$ in place of this interval for $k=0$.

\begin{lemma}\label{lem:Cupper}
$C_*\le U:=\big(q(p')^{q-1}\big)^{1/q}L^{1/r}$.
\end{lemma}

\begin{proof}
Let $g\ge0$ on $T$. Define $\tilde g=g(v_0)$ on $(0,1]$, $\tilde g=g(v_k)$ on $(s_{k-1},s_k]$ for $1\le k\le N$ and $\tilde g=0$ on $(s_N,\infty)$. Put $\tilde H(s)=\int_0^s\tilde g(u)\,du$. Then $H(v_k)=\tilde H(s_k)$ and $\int_0^\infty\tilde g^p\,du=\sum_kg(v_k)^p\sigma_k$. Since $\mu_k=\int_{s_k}^{s_{k+1}}\gamma s^{-\gamma-1}\,ds$ and $\tilde H$ is nondecreasing,
\[
\sum_{k=0}^N\mu_kH(v_k)^q\le\gamma\int_1^{e^L}\tilde H(s)^qs^{-\gamma-1}\,ds .
\]
Substitute $s=e^t$ and put $G(v)=\tilde g(e^v)e^{v/p}$ and $k(w)=e^{-w/p'}\mathbf 1_{(0,\infty)}(w)$. Then $\|G\|_{L^p(\mathbb R)}^p=\int_0^\infty\tilde g^p\,du$ and $\tilde H(e^t)=e^{t/p'}(k*G)(t)$. Since $\gamma=q/p'$, the factor $e^{qt/p'}$ cancels against $e^{-\gamma t}$. H\"older's inequality on $[0,L]$ with the exponent $p/q>1$ and Young's inequality with $\|k\|_{L^1}=p'$ give
\[
\gamma\int_0^L(k*G)(t)^q\,dt\le\gamma L^{1-q/p}\|k*G\|_{L^p}^q\le\gamma(p')^qL^{q/r}\|G\|_{L^p}^q .
\]
Since $\gamma(p')^q=q(p')^{q-1}$, this is the claim.
\end{proof}

\begin{lemma}\label{lem:Wlower}
Let $m\in\{0,1,\dots,N\}$, $\delta_m=e^{-\gamma mh}$ and $E_h=\max(1,b)/(e^{ah}-1)$. Then
\begin{equation}\label{eq:Wlower}
\Wf^r\ge\big(e^{\gamma h}-1\big)\,a^{-b}e^{-bh}\,(1-\delta_m)^{r/p}\,(N-m-E_h).
\end{equation}
\end{lemma}

\begin{proof}
Let $1\le j\le N$. Since $s_{j+1}-s_j=e^h\sigma_j$ and $0\le s^{-\gamma}-c\le M_j$ on $[s_j,s_{j+1}]$, we have
\begin{equation}\label{eq:cell}
\sigma_jM_j^{p'-1}\ge e^{-h}\int_{s_j}^{s_{j+1}}(s^{-\gamma}-c)^{p'-1}\,ds .
\end{equation}
Let $1\le k\le N-m$ and $s\le s_{k+1}$. Then $c\,s^{\gamma}\le(s_{k+1}/s_{N+1})^{\gamma}\le\delta_m$, which gives $s^{-\gamma}-c\ge(1-\delta_m)s^{-\gamma}$. Summing \eqref{eq:cell} over $1\le j\le k$ and using $\gamma(p'-1)=q/p$ gives
\[
F_k\ge\sum_{j=1}^k\sigma_jM_j^{p'-1}\ge\frac{e^{-h}(1-\delta_m)^{p'-1}}{a}\big(s_{k+1}^a-s_1^a\big).
\]
By \eqref{eq:exps}, $(s_{k+1}^a-s_1^a)^b=s_{k+1}^{\gamma}(1-e^{-akh})^b$. Also $\mu_k=s_k^{-\gamma}(1-e^{-\gamma h})$ and $s_{k+1}^\gamma s_k^{-\gamma}(1-e^{-\gamma h})=e^{\gamma h}-1$. With $(p'-1)b=r/p$ we obtain
\[
\mu_kF_k^b\ge\big(e^{\gamma h}-1\big)a^{-b}e^{-bh}(1-\delta_m)^{r/p}(1-e^{-akh})^b .
\]
For $0\le u\le1$ we have $(1-u)^b\ge1-\max(1,b)u$. Summing over $1\le k\le N-m$ gives
\[
\sum_{k=1}^{N-m}(1-e^{-akh})^b\ge N-m-\max(1,b)\sum_{k\ge1}e^{-akh}=N-m-E_h .
\]
Since $\Wf^r\ge\sum_{k=1}^{N-m}\mu_kF_k^b$, the lemma follows.
\end{proof}

\begin{proof}[Proof of Theorem~\ref{thm:main}(3)]
The chain above has $0<\Wf<\infty$. Take $m=\lfloor\sqrt N\rfloor$ and let $N$ be so large that $N-m>E_h$. Lemmas~\ref{lem:Cupper} and \ref{lem:Wlower} and $L=(N+1)h$ give
\[
\frac{C_*}{\Wf}\le\big(q(p')^{q-1}\big)^{1/q}\Big[\frac{e^{\gamma h}-1}{h}\,a^{-b}e^{-bh}(1-\delta_m)^{r/p}\,\frac{N-m-E_h}{N+1}\Big]^{-1/r}.
\]
We first let $N\to\infty$ with $h$ fixed. Since $\delta_m\to0$ and $(N-m-E_h)/(N+1)\to1$, we obtain
\[
\limsup_{N\to\infty}\frac{C_*}{\Wf}\le R(h):=\big(q(p')^{q-1}\big)^{1/q}\Big[\frac{e^{\gamma h}-1}{h}\,a^{-b}e^{-bh}\Big]^{-1/r}.
\]
We then let $h\to0$. Since $(e^{\gamma h}-1)/h\to\gamma$ and $b/r=1/p'$,
\[
\lim_{h\to0}R(h)=\big(q(p')^{q-1}\big)^{1/q}\Big(\frac q{p'}\Big)^{-1/r}a^{1/p'}=q^{1/p}(p'a)^{1/p'}=\clow ,
\]
because $1/q-1/r=1/p$, $(q-1)/q+1/r=1/p'$ and $p'a=(p-q)/(p-1)$. The argument needs $L=(N+1)h\to\infty$, which is why $N\to\infty$ is taken first. For fixed $h$ the bound is only $R(h)>\clow$. Indeed, $(R(h)/\clow)^{-r}=e^{\eta(h)}$ with $\eta(h)=\log\big((e^{\gamma h}-1)/(\gamma h)\big)-bh$. Then $\eta(0+)=0$ and $\eta'(h)\le\gamma-b<0$, since $xe^x/(e^x-1)\le1+x$ for $x>0$ and $b-\gamma=qr/(pp')>0$.
\end{proof}

\section{Two corollaries}\label{sec:cor}

\begin{corollary}\label{cor:branching}
Let $1<p<\infty$ and $0<q<p$. Over all rooted trees $T$ with countable vertex sets, all weights $\rho$ and all $\mu\ne0$ with $\Wf<\infty$,
\[
\sup\frac{C_*}{\Wf}=1,\qquad\inf\frac{C_*}{\Wf}=\clow .
\]
The supremum is attained by point masses on every tree. The infimum is approached by finite chains. It is not attained when $q\ne1$. In particular, branching does not change either best constant.
\end{corollary}

\begin{proof}
A chain is a rooted tree. The statements follow from Theorem~\ref{thm:main}.
\end{proof}

For $q\ne1$ every number in $(\clow,1]$ is the value of $C_*/\Wf$ for some finite chain, weight and $\mu$. Indeed, on a finite chain with a fixed weight, $\Wf$ depends continuously on $\mu\ne0$. The same holds for $C_*$, since $C_*^q$ is the maximum of $\sum_x\mu(x)H(x)^q$ over the compact set of $g\ge0$ with $\sum_yg(y)^p\sigma(y)=1$. Along the segment from a chain of Theorem~\ref{thm:main}(3) to a point mass on the same chain the ratio passes from a value below $\clow+\varepsilon$ to $1$.

The second corollary concerns the half-line. Let $\sigma$ be a Borel measure on $(0,\infty)$ with $\sigma((0,x])<\infty$ for every $x>0$. Let $\omega$ be a $\sigma$-finite Borel measure on $(0,\infty)$. Let $C_*$ be the least constant in
\begin{equation}\label{eq:line}
\Big(\int_{(0,\infty)}\Big(\int_{(0,x]}g\,d\sigma\Big)^qd\omega(x)\Big)^{1/q}\le C\Big(\int_{(0,\infty)}g^p\,d\sigma\Big)^{1/p}\qquad(g\ge0).
\end{equation}
Put $M(x)=\omega([x,\infty))$, $\Sigma(x)=\sigma((0,x])$, $F(x)=\int_{(0,x]}M^{p'-1}\,d\sigma$ and
\[
\Wf=\Big(\int_{(0,\infty)}F^{r/p'}\,d\omega\Big)^{1/r}.
\]
For weights, $d\sigma=v^{1-p'}dx$ and $d\omega=u\,dx$, the functional $\Wf$ is the member $B^{(2)}_{MR}(1/r)$ of the scale $B^{(2)}_{MR}(s)$ in \cite[Corollary 3]{PSW07}, where it is shown to be equivalent to $C_*$ for $1<q<p$. For general measures Okpoti, Persson and Sinnamon \cite[Theorem 2.2]{OPS08} characterized \eqref{eq:line} for $0<q<p$ by a scale of conditions of Maz'ya--Rozin type, without explicit constants.

\begin{lemma}\label{lem:chainrule}
Let $F:[0,\infty)\to[0,\infty)$ be nondecreasing and right-continuous with $F(0)=0$. Let $dF$ be its Lebesgue--Stieltjes measure on $(0,\infty)$. Let $\psi\ge0$ be locally integrable on $[0,\infty)$. Put $\psi_F(y)=(F(y)-F(y-))^{-1}\int_{F(y-)}^{F(y)}\psi\,dt$ if $F(y)>F(y-)$ and $\psi_F(y)=\psi(F(y))$ otherwise. Then $\int_{(0,x]}\psi_F\,dF=\int_0^{F(x)}\psi\,dt$ for every $x>0$.
\end{lemma}

\begin{proof}
Let $Q(t)=\inf\{y>0:F(y)\ge t\}$ for $0<t\le F(x)$. By right continuity, $Q(t)\le y$ if and only if $t\le F(y)$. So the image of the Lebesgue measure on $(0,F(x)]$ under $Q$ is $dF$ restricted to $(0,x]$. It follows that $\int_{(0,x]}\psi_F\,dF=\int_0^{F(x)}\psi_F(Q(t))\,dt$. Let $y=Q(t)$. Then $F(y-)\le t\le F(y)$. If $F$ is continuous at $y$, then $t=F(y)$ and $\psi_F(Q(t))=\psi(t)$. The jumps of $F$ are countable. On the interval of values $t$ with $Q(t)=y$ at a jump $y$, the constant $\psi_F(y)$ has the same integral as $\psi$. Summing over the jumps proves the lemma.
\end{proof}

\begin{corollary}\label{cor:line}
Let $1<p<\infty$ and $0<q<p$. Then $\clow\Wf\le C_*\le\Wf$ for all $\sigma$ and $\omega$ as above. Both factors are best possible.
\end{corollary}

\begin{proof}
\emph{Upper bound.} We may suppose $\Wf<\infty$. The set $\{M=0\}$ is a terminal interval of $\omega$-measure zero. Let $M(x)>0$ and $y\le x$. Then $M(y)\ge M(x)>0$. If also $F(x)=0$, then $\sigma((0,x])=0$ and $\int_{(0,x]}g\,d\sigma=0$. Such points contribute nothing. Since $\Wf<\infty$, we have $F(x)<\infty$ for $\omega$-almost every $x$. For such $x$ with $F(x)>0$, H\"older's inequality as in Lemma~\ref{lem:path} gives $\int_{(0,x]}g\,d\sigma\le\Gamma(x)^{1/p}F(x)^{1/p'}$ with $\Gamma(x)=\int_{(0,x]}g^pM^{-1}\,d\sigma$. By Tonelli's theorem $\int\Gamma\,d\omega\le\int_{\{M>0\}}g^p\,d\sigma$, since $\omega(\{x\ge y\})=M(y)$. H\"older's inequality with the exponents $p/q$ and $r/q$ completes the proof as in Section~\ref{sec:upper}. For $0<q\le1$ this is the argument of \cite[(5.5)]{Ka26}.

\emph{Lower bound.} Let $C_*<\infty$ and $E=\{\Sigma>0\}$. If $E=\varnothing$, then $\sigma=0$ and $\Wf=0$. There is nothing to prove in this case. Let $E\ne\varnothing$. Outside $E$ the inner integral in \eqref{eq:line} and the function $F$ vanish. Since $E$ is a terminal interval and $\sigma$ vanishes outside $E$, discarding the restriction of $\omega$ to the complement of $E$ changes neither $M$ on $E$ nor $F$. So this restriction can be discarded. For $x\in E$ the test function $\mathbf 1_{(0,x]}$ gives $M(x)\le C_*^q\Sigma(x)^{-q/p'}<\infty$. Choose $x_n\in E$ decreasing to $\inf E$, with $x_n=\inf E$ for all $n$ when $\inf E\in E$. Put $\omega_n=\omega|_{[x_n,n]}$. Then $\omega_n$ is finite. The function $F_n$ of $\omega_n$ satisfies $F_n\le\omega_n((0,\infty))^{p'-1}\Sigma$. Since $\omega_n$ is concentrated on $[x_n,n]$, this gives $\Wf(\omega_n)<\infty$. Monotone convergence gives $\Wf(\omega_n)\uparrow\Wf$. The least constant for $\omega_n$ is at most $C_*$. So let $\omega$ be finite with $\Wf<\infty$. The function $F$ is then finite, nondecreasing and right-continuous with $F(0)=0$. Its Lebesgue--Stieltjes measure is $dF=M^{p'-1}d\sigma$. With $\beta$ as in Section~\ref{sec:lower}, let $\psi(t)=t^\beta$ and $g=M^{p'-1}\psi_F$ on $\{M>0,\ F>0\}$ and $g=0$ elsewhere. The set $\{M>0,\ F=0\}$ is $\sigma$-null, because $F(y)=0$ there only when $\Sigma(y)=0$. Lemma~\ref{lem:chainrule} gives $\int_{(0,x]}g\,d\sigma=F(x)^{\beta+1}/(\beta+1)$. Jensen's inequality gives $(\psi_F)^p\le(\psi^p)_F$. Since $g^p\,d\sigma=M\psi_F^p\,dF$, Lemma~\ref{lem:chainrule} for $\psi^p$ and Tonelli's theorem give
\[
\int g^p\,d\sigma\le\int M(\psi^p)_F\,dF=\int_{(0,\infty)}\int_{(0,x]}(\psi^p)_F\,dF\,d\omega(x)=\frac{\Wf^r}{\beta p+1}.
\]
Step 5 of Section~\ref{sec:lower} now applies with $\omega$ in place of $\mu$. If $\Wf=0$ there is nothing to prove. If $\Wf>0$, then $\int_{(0,x]}g\,d\sigma>0$ on a set of positive $\omega$-measure. So $\int g^p\,d\sigma>0$.

\emph{Sharpness.} A chain with weights $\sigma_k$ and masses $\mu_k$ is the case $\sigma=\sum_k\sigma_k\delta_{\xi_k}$ and $\omega=\sum_k\mu_k\delta_{\xi_k}$ of \eqref{eq:line} with $\xi_k=k+1$. Indeed, $\int_{(0,\xi_k]}g\,d\sigma$ is the tree sum along the chain, the tail $M(\xi_k)$ equals $M(v_k)$ on the chain and the two functionals $\Wf$ coincide. Theorem~\ref{thm:main}(1) and (3) give the sharpness of both factors.
\end{proof}

If $dF$ has no atoms, then the Jensen step is an identity and Step 6 of Section~\ref{sec:lower} does not apply. A perturbation of the test function still gives strictness.

\begin{proposition}\label{prop:linestrict}
Let $1<p<\infty$, $0<q<p$ and $q\ne1$. If $0<\Wf<\infty$, then $C_*>\clow\Wf$ in \eqref{eq:line}.
\end{proposition}

\begin{proof}
There is nothing to prove if $C_*=\infty$. Let $C_*<\infty$ and $E=\{\Sigma>0\}$. As in the proof of Corollary~\ref{cor:line}, $\sigma$ vanishes outside $E$ and $M(x)\le C_*^q\Sigma(x)^{-q/p'}$ for $x\in E$. Hence $M^{p'-1}\le C_*^{q/(p-1)}\Sigma^{-q/p}$ on $E$. For $s=q/p<1$ we have $\Sigma(y)^{-s}\le\int_{\Sigma(y-)}^{\Sigma(y)}t^{-s}\,dt/(\Sigma(y)-\Sigma(y-))$ when $\Sigma(y)>\Sigma(y-)$. Lemma~\ref{lem:chainrule} for $\Sigma$ and $t^{-s}$ then gives $F(x)\le C_*^{q/(p-1)}\Sigma(x)^{1-s}/(1-s)<\infty$ for every $x>0$. So $F$ is finite, nondecreasing and right-continuous with $F(0+)=0$. Also $dF=M^{p'-1}d\sigma$. Here $M<\infty$ on $E$, which carries $\sigma$ and $dF$.

Let $g_0$ be the test function of the lower bound in the proof of Corollary~\ref{cor:line}. That part of the proof uses only these properties of $F$ and Tonelli's theorem. It gives $\int_{(0,x]}g_0\,d\sigma=F(x)^{\beta+1}/(\beta+1)$ and $\int g_0^p\,d\sigma\le\Wf^r/(\beta p+1)$. Suppose that $dF$ has an atom at $y$. Then $0<M(y)<\infty$. Jensen's inequality on $[F(y-),F(y)]$ is strict because $\beta\ne0$. The bound for $\int g_0^p\,d\sigma$ is then strict, since both sides are finite. Step 5 of Section~\ref{sec:lower} gives $C_*>\clow\Wf$.

Suppose now that $F$ is continuous. Then $g_0=M^{p'-1}F^\beta$ $\sigma$-almost everywhere on $\{M>0\}$. Both bounds above are identities. For $g\ge0$ with $0<\int g^p\,d\sigma<\infty$ let $R(g)$ be the ratio of the left side of \eqref{eq:line} to $(\int g^p\,d\sigma)^{1/p}$. Then $R(g_0)=\clow\Wf$ by \eqref{eq:cbeta}. Put $\chi(t)=t/(1+t)$ and $\Lambda_s(u)=\int_0^1\chi(uz^{1/s})\,dz$ for $s>0$ and $u\ge0$. For $|\varepsilon|\le1/2$ let $g_\varepsilon=g_0(1+\varepsilon\chi(F))$. Lemma~\ref{lem:chainrule} and the substitution $t=F(x)z^{1/(\beta+1)}$ give
\[
\int_{(0,x]}g_\varepsilon\,d\sigma=\frac{F(x)^{\beta+1}}{\beta+1}\big(1+\varepsilon\Lambda_{\beta+1}(F(x))\big).
\]
In the same way Tonelli's theorem gives $\int g_0^p\chi(F)\,d\sigma=\int F^{\beta p+1}\Lambda_{\beta p+1}(F)\,d\omega/(\beta p+1)$. Since $1/2\le1+\varepsilon\chi\le3/2$, dominated convergence allows differentiation under the integrals. With $q(\beta+1)=\beta p+1$ we get
\[
\frac{d}{d\varepsilon}\log R(g_\varepsilon)\Big|_{\varepsilon=0}=\Wf^{-r}\int F^{\beta p+1}\big(\Lambda_{\beta+1}(F)-\Lambda_{\beta p+1}(F)\big)\,d\omega .
\]
For $0<z<1$ the power $z^{1/s}$ increases strictly with $s$. Since $\chi$ is strictly increasing, $\Lambda_s(u)$ increases strictly with $s$ for every $u>0$. Now $(\beta p+1)-(\beta+1)=(p-1)\beta\ne0$. Also $\omega(\{F>0\})>0$ because $\Wf>0$. Hence the derivative is not zero. For a small $\varepsilon$ of the right sign $R(g_\varepsilon)>\clow\Wf$. This gives $C_*>\clow\Wf$.
\end{proof}

\section{Remarks}\label{sec:remarks}

\subsection{Functionals of Maz'ya--Rozin type}
On the half-line the least constant in \eqref{eq:line} is also equivalent to the Maz'ya--Rozin functional \cite{Ma11,SS96,Ka26}. Its Lebesgue--Stieltjes form is equivalent to $C_*$ for every $0<q<p$ (see \cite[Theorem 2.1]{GP25} for weights). By Tonelli's theorem and, for the upper bound, \cite[Lemma 3.6]{Ka26}, this form lies between the functional $\mathcal A$ of \cite[(2.5)]{Ka26} and $(r/q)^{1/r}\mathcal A$. For $1\le q<p$ it is at most $C_*$ by \cite[Theorem 2.6]{Ka26}. On a tree the natural analogues use the ancestral mass $\Sigma(x)=\sigma(P(x))$, with $\Sigma(o^-)=0$. With $b=r/p'$ as in Section~\ref{sec:sharp}, let
\[
\AT^r=\sum_x\mu(x)M(x)^{r/p}\Sigma(x)^{r/p'},\qquad \BT^r=\sum_yM(y)^{r/q}\big(\Sigma(y)^b-\Sigma(y^-)^b\big).
\]
On a chain $\AT$ and $\BT$ are the discrete forms of the functionals $\mathcal A$ and $\mathcal B$ of \cite[(2.5) and (2.14)]{Ka26}. In \cite{Ka26} the functional $\mathcal B$ is defined for $1\le q<p$. Here the same formula is used for all $0<q<p$. Since $M$ is nonincreasing along each $P(x)$, $F\ge M^{p'-1}\Sigma$ and so $\AT\le\Wf$ on every tree.

\begin{lemma}\label{lem:P}
If $1\le q<p$, then $\BT\le\Wf$ on every tree.
\end{lemma}

\begin{proof}
There is nothing to prove if $\Wf=\infty$. Let $\Wf<\infty$, $y\in P(x)$ and $\mu(x)>0$. Write $F(y)^b-F(y^-)^b=\int_{F(y^-)}^{F(y)}bt^{b-1}\,dt$ and substitute $t=F(y^-)+M(y)^{p'-1}(u-\Sigma(y^-))$ with $u\in[\Sigma(y^-),\Sigma(y)]$. Since $M$ is nonincreasing along $P(y)$, $F(y^-)\ge M(y)^{p'-1}\Sigma(y^-)$ and so $t\ge M(y)^{p'-1}u$. Now $b\ge1$ because $q\ge1$. Hence
\[
F(y)^b-F(y^-)^b\ge M(y)^{(p'-1)b}\big(\Sigma(y)^b-\Sigma(y^-)^b\big)=M(y)^{r/p}\big(\Sigma(y)^b-\Sigma(y^-)^b\big).
\]
Summing over $P(x)$, multiplying by $\mu(x)$ and applying \eqref{eq:fubini} gives $\Wf^r\ge\sum_yM(y)^{r/p+1}(\Sigma(y)^b-\Sigma(y^-)^b)$. This is $\BT^r$ because $r/p+1=r/q$.
\end{proof}

For $0<q\le1$ we have $0<b\le1$. The function $t^{b-1}$ is then nonincreasing. For finitely supported $\mu$ the same substitution gives $F(y)^b-F(y^-)^b\le M(y)^{r/p}(\Sigma(y)^b-\Sigma(y^-)^b)$, hence $\Wf\le\BT$. Monotone convergence over the measures $\mu_n=\mu\mathbf 1_{T_n}$ of Section~\ref{sec:lower} extends this to every $\mu$. So $C_*\le\Wf\le\BT$ for $0<q\le1$.

By Theorem~\ref{thm:main}(2), $\AT$ is bounded by $C_*/\clow$. For $1\le q<p$ Proposition~\ref{prop:BC} below gives $\BT\le C_*$. For $q=1$ we have $r=p'$ and $b=1$. Then \eqref{eq:fubini} gives $\BT^{p'}=\sum_y\sigma(y)M(y)^{p'}=\Wf^{p'}$. Hence $\BT=\Wf=C_*$ when $q=1$. The converse bound fails for $\AT$ when $0<q<p$ and for $\BT$ when $1<q<p$.

\begin{proposition}\label{prop:fail}
Let $1<p<\infty$.
\begin{enumerate}
\item For every $0<q<p$ the ratio $C_*/\AT$ is unbounded on binary trees.
\item For every $1<q<p$ the ratio $C_*/\BT$ is unbounded on spherically symmetric trees.
\end{enumerate}
\end{proposition}

\begin{proof}
(1) Let $T$ be the binary tree of depth $n$, let $\sigma\equiv1$ and let $\mu$ be $2^{-n}$ at each of the $2^n$ leaves. At the leaves $M=2^{-n}$ and $\Sigma=n+1$, which gives $\AT^r=2^{-nr/p}(n+1)^{r/p'}\to0$ as $n\to\infty$. The function $g=\mathbf 1_{\{o\}}$ gives $H\equiv1$ and so $C_*\ge1$.

(2) Let $1<q<p$. In this range $b>1$. Fix $\alpha\in(0,1)$, put $\theta=\alpha(p-1)$ and let $n_k=2^{\lfloor\theta\log_2(k+1)\rfloor}$ for $k\ge0$. Then $n_0=1$, $n_{k-1}$ divides $n_k$ and $(k+1)^\theta/2<n_k\le(k+1)^\theta$. Let $T$ have $n_k$ vertices at level $k\le D$, where each vertex at level $k-1$ has $n_k/n_{k-1}$ children. Let $\sigma\equiv1$ and let $\mu$ be $1/n_D$ at each vertex of level $D$. A vertex at level $k$ has $M=1/n_k$ and $\Sigma=k+1$. So $F$ is constant on the level $D$. By Theorem~\ref{thm:main}(1),
\[
C_*^r=\Wf^r=\Big(\sum_{k=0}^Dn_k^{1-p'}\Big)^b\ge\Big(\sum_{k=0}^D(k+1)^{-\alpha}\Big)^b\ge\frac{\big((D+2)^{1-\alpha}-1\big)^b}{(1-\alpha)^b},
\]
since $\theta(p'-1)=\alpha$. Since $1-r/q=-r/p$ and $\theta r/p=\alpha b$, we also have
\[
\BT^r=\sum_{k=0}^Dn_k^{-r/p}\big((k+1)^b-k^b\big)\le2^{r/p}b\sum_{j=1}^{D+1}j^{b(1-\alpha)-1}\le2^{r/p}\Big(b+\frac{(D+2)^{b(1-\alpha)}}{1-\alpha}\Big).
\]
Letting $D\to\infty$ gives $\liminf_{D}C_*^r/\BT^r\ge2^{-r/p}(1-\alpha)^{1-b}$. This tends to $\infty$ as $\alpha\uparrow1$ because $b>1$.
\end{proof}

\begin{remark}\label{rem:Bsmall}
For $0<q<1$ the bound $C_*\le\Wf\le\BT$ holds on every tree (see the paragraph after Lemma~\ref{lem:P}). The equivalence of $\BT$ with $C_*$ fails in the other direction. Take the trees and measures from the proof of Proposition~\ref{prop:fail}(2), which do not depend on $q$. Then
\[
\liminf_{D\to\infty}\frac{\BT^r}{C_*^r}\ge2^{-r/p}(1-\alpha)^{b-1}.
\]
The right side is unbounded as $\alpha\uparrow1$ because $b<1$.
\end{remark}

\begin{proof}
Here $0<b<1$. We keep $\theta$, $n_k$ and $D$ from the proof of Proposition~\ref{prop:fail}(2). As there, $C_*^r=\Wf^r=(\sum_{k=0}^Dn_k^{1-p'})^b$. The bound $n_k>(k+1)^\theta/2$, the identity $\theta(p'-1)=\alpha$ and $(p'-1)b=r/p$ give
\[
C_*^r\le2^{r/p}\Big(\sum_{k=0}^D(k+1)^{-\alpha}\Big)^b\le2^{r/p}\Big(1+\frac{(D+1)^{1-\alpha}}{1-\alpha}\Big)^b.
\]
The mean value theorem gives $(k+1)^b-k^b\ge b(k+1)^{b-1}$, because $t^{b-1}$ is nonincreasing. With $n_k\le(k+1)^\theta$ and $\theta r/p=\alpha b$ we obtain
\[
\BT^r=\sum_{k=0}^Dn_k^{-r/p}\big((k+1)^b-k^b\big)\ge b\sum_{j=1}^{D+1}j^{b(1-\alpha)-1}\ge\frac{(D+2)^{b(1-\alpha)}-1}{1-\alpha}.
\]
The last step uses $0<b(1-\alpha)<1$. The quotient of the two bounds tends to $2^{-r/p}(1-\alpha)^{b-1}$ as $D\to\infty$.
\end{proof}

\begin{proposition}\label{prop:BC}
Let $1<p<\infty$ and $1\le q<p$. Then $\BT\le C_*$ on every tree. Equality holds when $\mu$ is a point mass.
\end{proposition}

\begin{proof}
A direct computation shows that for $A\ge0$ and $B>0$ the maximum of $v\mapsto\frac rqAv^q-\frac rpBv^p$ over $v\ge0$ is $A^{r/q}B^{-r/p}$. With $A=\sum_x\mu(x)H(x)^q$ and $B=\sum_yg(y)^p\sigma(y)$ this gives
\begin{equation}\label{eq:var}
C_*^r=\sup_{0\le g\in\ell^p(\sigma)}\Big(\frac rq\sum_x\mu(x)H(x)^q-\frac rp\sum_yg(y)^p\sigma(y)\Big).
\end{equation}
Put $\Phi_{m,t}(u)=\frac rqmu^q-\frac rpu^pt^{1-p}$ for $m\ge0$, $t>0$ and $u\ge0$. Its maximum $m^{r/q}t^b$ is attained at the point $u_{m,t}$ with $u_{m,t}^{p-q}=mt^{p-1}$. This point satisfies $u_{m,t}^q=m^{r/p}t^b$.

Let $T$ be finite and let $\operatorname{ch}(y)$ be the set of children of $y$. For a vertex $y$ and $t>0$ let $V(y,t)$ be the supremum of
\[
\frac rq\sum_{x\in S(y)}\mu(x)\Big(u+\sum_{w\in P(x)\setminus P(y)}g(w)\sigma(w)\Big)^q-\frac rpu^pt^{1-p}-\frac rp\sum_{w\in S(y)\setminus\{y\}}g(w)^p\sigma(w)
\]
over $u\ge0$ and $g\ge0$. By \eqref{eq:var} with $g(y)=u/t$, the number $V(y,t)$ is $C_*^r$ for the tree $S(y)$ with $\sigma(y)$ replaced by $t$. It is finite by Theorem~\ref{thm:main}(1). In particular $V(o,\sigma(o))=C_*^r$. We claim that
\begin{equation}\label{eq:Vrec}
V(y,t)\ge t^b\Big(M(y)^{r/q}-\sum_{z\in\operatorname{ch}(y)}M(z)^{r/q}\Big)+\sum_{z\in\operatorname{ch}(y)}V\big(z,t+\sigma(z)\big).
\end{equation}
Let $\varepsilon>0$ and $z\in\operatorname{ch}(y)$. Given a pair $(u',g)$ admissible for $V(z,t+\sigma(z))$, put $g(z)=u'/(t+\sigma(z))$ and $u_z=g(z)t$. Then $u_z+g(z)\sigma(z)=u'$ and $u_z^pt^{1-p}+g(z)^p\sigma(z)=u'^p(t+\sigma(z))^{1-p}$. Starting from a nearly optimal pair we obtain $u_z\ge0$ and $g_z\ge0$ on $S(z)$ with
\[
\frac rq\sum_{x\in S(z)}\mu(x)\big(u_z+G_z(x)\big)^q-\frac rpu_z^pt^{1-p}-\frac rp\sum_{w\in S(z)}g_z(w)^p\sigma(w)\ge V\big(z,t+\sigma(z)\big)-\varepsilon,
\]
where $G_z(x)=\sum_{w\in P(x)\setminus P(y)}g_z(w)\sigma(w)$. Define $g=g_z$ on $S(z)$ for every $z\in\operatorname{ch}(y)$. Fix $u\ge\bar u$, where $\bar u=\max_zu_z$ and $\bar u=0$ if $y$ has no children. Since $q\ge1$ and $u\ge u_z\ge0$, we have $(u+G)^q-(u_z+G)^q\ge u^q-u_z^q$ for $G\ge0$. With $M(y)=\mu(y)+\sum_zM(z)$ the pair $(u,g)$ gives
\[
V(y,t)\ge\Phi_{M(y),t}(u)-\sum_{z\in\operatorname{ch}(y)}\Phi_{M(z),t}(u_z)+\sum_{z\in\operatorname{ch}(y)}\Big(V\big(z,t+\sigma(z)\big)-\varepsilon\Big).
\]
Each $\Phi_{M(z),t}(u_z)$ is at most $M(z)^{r/q}t^b$. If $\bar u\le u_{M(y),t}$, the choice $u=u_{M(y),t}$ gives $\Phi_{M(y),t}(u)=M(y)^{r/q}t^b$. Otherwise $\bar u=u_j>u_{M(y),t}$ for a child $j$. We take $u=u_j$ and use $u_j^q>u_{M(y),t}^q=M(y)^{r/p}t^b$. The convexity of $s\mapsto s^{r/q}$ gives
\[
\Phi_{M(y),t}(u_j)-\Phi_{M(j),t}(u_j)=\frac rq\big(M(y)-M(j)\big)u_j^q\ge t^b\big(M(y)^{r/q}-M(j)^{r/q}\big).
\]
In both cases letting $\varepsilon\to0$ gives \eqref{eq:Vrec}.

Put $\Sigma_{y,t}(w)=t+\sigma(P(w)\setminus P(y))$ for $w\in S(y)$. Induction on the height of $S(y)$ turns \eqref{eq:Vrec} into
\[
V(y,t)\ge\sum_{w\in S(y)}\Sigma_{y,t}(w)^b\Big(M(w)^{r/q}-\sum_{z\in\operatorname{ch}(w)}M(z)^{r/q}\Big).
\]
For $y=o$ and $t=\sigma(o)$ we have $\Sigma_{o,\sigma(o)}=\Sigma$. Collecting the terms with the same $M(w)^{r/q}$ and using $\Sigma(o^-)=0$, we see that the right side is $\sum_wM(w)^{r/q}(\Sigma(w)^b-\Sigma(w^-)^b)=\BT^r$. This proves $\BT\le C_*$ on finite trees.

For a general tree let $T_n$, $\mu_n=\mu\mathbf 1_{T_n}$ and $M_n$ be as in Section~\ref{sec:lower}. Outputs on $T_n$ do not depend on the values of $g$ outside $T_n$. The least constant for $\mu_n$ is at most $C_*$ and equals the least constant on the finite tree $T_n$. Since $M_n$ vanishes outside $T_n$, the functional $\BT$ of $\mu_n$ is the one of $T_n$. By monotone convergence it increases to $\BT$, because $M_n\uparrow M$. This gives $\BT\le C_*$ on every tree.

For $\mu=m\delta_x$ we have $M=m$ on $P(x)$ and $M=0$ elsewhere. The sum defining $\BT^r$ telescopes to $m^{r/q}\Sigma(x)^b$. This equals $\Wf^r=m\,(m^{p'-1}\Sigma(x))^b$, since $1+(p'-1)b=r/q$. Theorem~\ref{thm:main}(1) gives $C_*=\Wf$ for point masses.
\end{proof}

Since $C_*\le\Wf$, Proposition~\ref{prop:BC} contains Lemma~\ref{lem:P}.

On a chain $C_*\le\kappa\AT$ with $\kappa$ depending only on $p$ and $q$ \cite[Theorem 2.5]{Ka26}. Since $\AT\le\Wf\le C_*/\clow$, the functional $\AT$ is equivalent to $C_*$ on chains. This extends to $\BT$ for every $0<q<p$, because Tonelli's theorem and, for the right inequality, \cite[Lemma 3.6]{Ka26} give $\AT\le\BT\le(r/q)^{1/r}\AT$ on chains. For $1\le q<p$ the bound $\BT\le C_*$ holds on every tree by Proposition~\ref{prop:BC}. On chains it also follows from \cite[Theorem 2.6]{Ka26}. To our knowledge it is new for $1<q<p$ on trees that are not chains. Proposition~\ref{prop:fail} shows that the equivalence for $\AT$ is lost across branches, whereas Theorem~\ref{thm:main} holds with the same constants on every tree. The equivalence for $\BT$ is lost for every $q\ne1$, by Proposition~\ref{prop:fail}(2) when $1<q<p$ and by Remark~\ref{rem:Bsmall} when $0<q<1$. It survives at $q=1$, where $\BT=C_*$ on every tree. For $p=q$ an example of Evans, Harris and Pick \cite[Example 5.3]{EHP95} already shows that the chain condition need not control the norm on a tree that is not a chain. This example is recalled in \cite[Section 2]{LO23}. The reason is that $\AT$ and $\BT$ use the ancestral mass $\Sigma$, which ignores how the subtree masses split at each vertex. The potential $W(\mu)$ records this splitting.

\subsection{Relation to Verbitsky's theorem}
Verbitsky \cite[Theorem 1.1(i)]{Ve18} characterized the $(s,t)$ inequality $\|G(f\,d\nu)\|_{L^t(\nu)}\le C\|f\|_{L^s(\nu)}$ for $0<t<s$ and $s>1$, for positive lower semicontinuous quasi-symmetric kernels $G$ that satisfy the weak maximum principle. The tree Green kernel $G(x,x')=\Sigma(x\wedge x')$, where $x\wedge x'$ is the last common vertex of $P(x)$ and $P(x')$, is symmetric and satisfies the maximum principle with constant one. Indeed, let $\nu\ge0$ and $x\in T$ with $G\nu(x)>0$. Let $z$ be the last vertex of $P(x)$ with $\nu(S(z))>0$. Then $G\nu(x)=G\nu(z)\le G\nu(x')$ for every $x'\in S(z)$ with $\nu(x')>0$. For $p=2$ and $1<q<2$, the identity $\|JJ^*\|=\|J\|^2$ for $Jg=I(g\sigma)$ from $\ell^2(\sigma)$ to $\ell^q(\mu)$ turns \eqref{eq:hardy} into this inequality on $(T,\mu)$ with $(s,t)=(q',q)$ and $C=C_*^2$. Then $G\mu=W(\mu)$. The condition of \cite{Ve18} becomes $\Wf<\infty$. The kernel in \cite{Ve18} is positive. Ours is positive too, since $o\in P(x\wedge x')$ gives $G(x,x')\ge\sigma(o)>0$ for all $x,x'\in T$. The necessity part of the proof of \cite[Theorem 1.1(i)]{Ve18} rests on the pointwise inequality \cite[(3.1)]{Ve18}. Since the weak maximum principle holds here with constant one, this argument gives $C_*\ge(2-q)^{1/2}\Wf$. This factor is smaller than $c_{2,q}=(q(2-q))^{1/2}$. The sufficiency part of that proof uses Marcinkiewicz interpolation and does not give the factor $1$.

\subsection{Relation to earlier half-line results}
The paper \cite{Ka26} treats \eqref{eq:line} with the functional $\mathcal A$ of Maz'ya--Rozin type. Its Theorem 2.7(1) states $C_*\ge\lambda^\flat_{p,q}\mathcal A$ with $\lambda^\flat_{p,q}=\clow$. Here $\mathcal A^r=\int M^{r/p}\Sigma^{r/p'}\,d\omega$, with $M$ and $\Sigma$ as in Section~\ref{sec:cor}. Since $M$ is nonincreasing, $F\ge M^{p'-1}\Sigma$ and so $\Wf\ge\mathcal A$ on the half-line. Corollary~\ref{cor:line} thus contains \cite[Theorem 2.7(1)]{Ka26} and hence the left inequality of \cite[Theorem 2.7(2)]{Ka26}, with a different proof. It also gives the case $q=1$ of \cite[Theorem 2.6]{Ka26}. Indeed, for $q=1$ the functional $\mathcal B$ of \cite[(2.14)]{Ka26} satisfies $\mathcal B^{p'}=\int M^{p'}\,d\sigma=\int F\,d\omega=\Wf^{p'}$ by Tonelli's theorem. Corollary~\ref{cor:line} then gives $C_*=\mathcal B$. In \cite{Ka26} this case follows from duality. For $1\le q<p$ a direct computation also gives the point-mass clause $\mathcal A=\mathcal B=C_*$ of \cite[Theorem 2.6]{Ka26}. For $0<q\le1$ the upper bound in Corollary~\ref{cor:line} is the estimate \cite[(5.5)]{Ka26}. At $q=1$ Corollary~\ref{cor:line} gives $\mathcal A\le\Wf=C_*=\mathcal B$. By \cite[Lemma 3.6]{Ka26} and Tonelli's theorem also $\mathcal B\le(r/q)^{1/r}\mathcal A=(p')^{1/p'}\mathcal A$. This gives both bounds of \cite[Theorem 2.5(3)]{Ka26}. The other results of \cite{Ka26}, among them the upper bound of \cite[Theorem 2.5(1)]{Ka26} and the optimality in \cite[Theorem 2.5(2)]{Ka26}, are not recovered here. For $1<q<p$ Proposition~\ref{prop:BC} gives $\BT\le C_*$ on every tree. On chains this is the discrete form of the bound $\mathcal B\le C_*$ of \cite[Theorem 2.6]{Ka26}. Remark~\ref{rem:lineB} below derives the half-line bound from it by discretization. For $1\le q<p$, Corollary~\ref{cor:line} and \cite[Theorem 2.5]{Ka26} together give $\Wf\le(p/(p-q))^{1/p'}\mathcal A$ on the half-line, because $(p')^{1/p'}q^{1/p}/\clow=(p/(p-q))^{1/p'}$. On trees the analogue $\AT$ of $\mathcal A$ does not control $C_*$, by Proposition~\ref{prop:fail}(1). For $0<q\le1$ the functional $\BT$ does, since $C_*\le\Wf\le\BT$ (see the paragraph after Lemma~\ref{lem:P}).

\begin{remark}\label{rem:WA}
On chains the comparison of $\Wf$ with $\AT$ has an explicit best constant. Over all finite chains, weights and $\mu\ne0$, the least constant $K$ in $\Wf\le K\AT$ is $(r/q)^{1/r}$ for $0<q\le1$ and $(p/(p-q))^{1/p'}$ for $1\le q<p$.
\end{remark}

\begin{proof}
Let $0<q\le1$. By the paragraph after Lemma~\ref{lem:P}, $\Wf\le\BT$ on every tree. On chains $\BT\le(r/q)^{1/r}\AT$, as noted after Proposition~\ref{prop:BC}. To see sharpness, let $n\ge1$ and $\varepsilon>0$. Let $T$ be the chain $v_0<\dots<v_n$ with $\sigma(v_0)=1$, $\mu(v_0)=0$, $\sigma(v_j)=\varepsilon$ and $\mu(v_j)=1/n$ for $1\le j\le n$. As $\varepsilon\to0$ we get $F(v_j)\to1$ and $\Sigma(v_j)\to1$ for $j\ge1$. With $M(v_j)=(n-j+1)/n$ this gives $\Wf^r\to1$ and $\AT^r\to n^{-1}\sum_{i=1}^n(i/n)^{r/p}$. The last sum tends to $\int_0^1u^{r/p}\,du=q/r$ as $n\to\infty$, because $1+r/p=r/q$.

Let $1\le q<p$. In the proof of Corollary~\ref{cor:line} a chain is written as a case of \eqref{eq:line} with the same $\Wf$. Its functional $\mathcal A$ equals $\AT$. The bound $\Wf\le(p/(p-q))^{1/p'}\mathcal A$ stated above gives $\Wf\le(p/(p-q))^{1/p'}\AT$. Sharpness follows from the chains of Section~\ref{sec:sharp}. There the powers of $s_k$ cancel because $\gamma r/q=b$, which gives
\[
\AT^r=(1-e^{-\gamma h})\sum_{k=0}^N\big(1-e^{-\gamma(N+1-k)h}\big)^{r/p}\le(N+1)(1-e^{-\gamma h}).
\]
Lemma~\ref{lem:Wlower} with $m=\lfloor\sqrt N\rfloor$ yields $\liminf_{N\to\infty}\Wf^r/\AT^r\ge e^{(\gamma-b)h}a^{-b}$. As $h\to0$ the right side tends to $a^{-b}=(p/(p-q))^b$. This is the claim, since $b/r=1/p'$.
\end{proof}

\begin{remark}\label{rem:lineB}
Let $1\le q<p$ and $b=r/p'$. Proposition~\ref{prop:BC} gives a second proof of the bound $\mathcal B\le C_*$ of \cite[Theorem 2.6]{Ka26} for \eqref{eq:line}, where $\mathcal B^r=\int M^{r/q}\,d(\Sigma^b)$ is the functional of \cite[(2.14)]{Ka26}. The approximation in \cite[Section 5.4, pp.~24--25]{Ka26} reduces it to measures $\omega'$ with atoms $w_1,\dots,w_k$ at points $0<s_1<\dots<s_k$, with $\Sigma(s_1)>0$ and with least constant $C'\le C_*$. Put $s_0=0$. Each $i$ with $\Sigma(s_i)>\Sigma(s_{i-1})$ gives a vertex $v_i$ of a chain, with $\sigma(v_i)=\Sigma(s_i)-\Sigma(s_{i-1})$ and $\mu(v_i)=w_i+\dots+w_{i^+-1}$, where $i^+$ is the next such index or $k+1$. This merges each cell $(s_{i-1},s_i]$ of zero $\sigma$-measure with the cell before it. The chain has $\Sigma(v_i)=\Sigma(s_i)$, $\Sigma(v_i^-)=\Sigma(s_{i-1})$ and $M(v_i)=\omega'([s_i,\infty))$. By \cite[(2.15)]{Ka26} its functional $\BT$ is $\mathcal B$ for $\omega'$. Lift a function $g$ on the chain to the function $\tilde g$ equal to $g(v_i)$ on $(s_{i-1},s_i]$ for each vertex $v_i$ and to $0$ elsewhere. Then $\int\tilde g^p\,d\sigma=\sum_yg(y)^p\sigma(y)$. Also $\int_{(0,s_j]}\tilde g\,d\sigma=H(v_i)$ for the vertex $v_i$ that carries $w_j$. Hence the least constant of the chain is at most $C'$. Proposition~\ref{prop:BC} gives $\mathcal B(\omega')\le C'\le C_*$ when $\omega'\ne0$.
\end{remark}

\section*{Statements and Declarations}
\noindent\emph{Funding.} No funding was received for this work.

\noindent\emph{Competing interests.} The author has no competing interests to declare.

\noindent\emph{Ethics approval.} Not applicable.

\begin{sloppypar}\noindent\emph{Data availability.} No external datasets were used or analyzed. Online Resource~1 (\texttt{ESM\_1.py}) uses Python~3 and NumPy. It tests the main estimates on pseudo-random trees with a fixed seed and the bounds of Section~\ref{sec:sharp} on chains. It also tests examples from Section~\ref{sec:remarks}, the chain rule of Lemma~\ref{lem:chainrule} and the first variation in Proposition~\ref{prop:linestrict} on the half-line. The bound of Proposition~\ref{prop:BC} is tested on pseudo-random trees and the constant of Remark~\ref{rem:WA} on chains. Online Resource~2 (\texttt{ESM\_2.txt}) contains its output after a six-line header. These checks are diagnostic. No proof relies on them.\end{sloppypar}

\section*{Declaration of AI}
During the preparation of this manuscript, the author used Hark to assist with language editing, to improve the clarity and organization of the exposition, to prepare the \LaTeX{} source and to provide supportive checks of certain mathematical calculations and arguments. All mathematical statements, proofs, derivations, and conclusions were written and verified by the author, who takes full responsibility for the content.

\end{document}